\ifdefined\XeTeXversion\else\pdfoutput=1\fi
\documentclass[11pt,reqno]{amsart}

\usepackage[T1]{fontenc}
\usepackage[utf8]{inputenc}
\usepackage{amsmath,amssymb,amsthm}
\usepackage[letterpaper,margin=0.75in]{geometry}
\usepackage{booktabs}
\usepackage[numbers,sort&compress]{natbib}
\usepackage[hidelinks]{hyperref}

\DeclareMathOperator{\vol}{vol}
\DeclareMathOperator{\conv}{conv}

\DeclareMathOperator{\spn}{span}

\newcommand{\repobase}{https://github.com/csabamedgyeswork/inscribed-polytopes}
\newcommand{\repocommit}{maxvol-d5-n9-v1}
\newcommand{\repohref}{\href{\repobase}{\texttt{\repobase}}}
\newcommand{\artpath}[1]{\href{\repobase/tree/\repocommit/#1}{\nolinkurl{#1}}}

\newcounter{artifact}
\newenvironment{artifactlist}
  {\sloppy 
   \begin{list}{[R\arabic{artifact}]}
     {\usecounter{artifact}%
      \setlength{\labelwidth}{3.1em}\setlength{\leftmargin}{3.7em}%
      \setlength{\labelsep}{0.6em}\setlength{\itemsep}{0.15ex}%
      \setlength{\parsep}{0pt}}}
  {\end{list}}
\newcommand{\artifact}[3]{\item\label{art:#1}\artpath{#2}, #3}
\newcommand{\artref}[1]{\hyperref[art:#1]{[R\ref*{art:#1}]}}

\newtheorem{theorem}{Theorem}[section]
\newtheorem{proposition}[theorem]{Proposition}
\newtheorem{lemma}[theorem]{Lemma}
\newtheorem{corollary}[theorem]{Corollary}
\theoremstyle{definition}
\newtheorem{definition}[theorem]{Definition}

\newcommand{\citedname}{}
\newtheorem*{citedstatement}{\citedname}
\newenvironment{cited}[2]
  {\renewcommand{\citedname}{#1}\begin{citedstatement}[#2]}
  {\end{citedstatement}}

\title[Inscribed $5$-polytopes of maximal volume with nine vertices]
      {Inscribed $5$-polytopes of maximal volume\\ with nine vertices}
\author{Csaba Medgyes}
\address{Budapest, Hungary\newline
  ORCID: \href{https://orcid.org/0000-0002-2401-2140}{0000-0002-2401-2140}}
\email{csaba.medgyes.work@gmail.com}


\begin{document}

\begin{abstract}
  We determine the largest volume of a $5$-polytope with nine vertices
  inscribed in the unit sphere $\mathbb{S}^{4}$. It is $\sqrt{3}/10$, and it
  is attained only by the convex hull of a regular triangle and three
  diameters of $\mathbb{S}^{4}$ in four mutually orthogonal linear subspaces,
  up to orthogonal transformations. Nine is the smallest number of vertices
  for which the results of Horv\'ath and L\'angi do not determine the
  maximiser in dimension five. By another result of theirs, a polytope of
  maximal volume is simplicial, so it suffices to bound the volume of each of
  the $322$ combinatorial types of simplicial $5$-polytopes with nine
  vertices. For the type of the optimum, whose boundary complex is the join
  of the boundary of a triangle and three $0$-spheres, the volume is a single
  determinant, and we obtain a sharp bound from Fischer's inequality and a
  bound on the area vector of a triangle. Each of the other $321$ types is
  excluded by a sum-of-squares certificate, verified in exact rational
  arithmetic, which bounds the volume of every inscribed polytope of that
  type below the optimum.
\end{abstract}

\maketitle

\section{Introduction}
\label{sec:intro}

Which convex polytope with $n$ vertices, inscribed in the unit sphere
$\mathbb{S}^{d-1}$ of $\mathbb{R}^{d}$, has the largest volume? In three
dimensions the answer is known for $n \leq 10$ and for $n = 12$ and $32$, by
the work of Fejes T\'{o}th \cite[pp.~263--264]{fejes-toth-1964}, Berman and
Hanes \cite{berman-hanes-1970}, Wimmer \cite{wimmer-1998}, Hoehner and Ledford
\cite{hoehner-ledford-2026} and Hoehner \cite{hoehner-2026}. In higher
dimensions, Horv\'{a}th and L\'{a}ngi showed that maximisers are simplicial
\cite[Lemma~1]{horvath-langi-2016}. For $n = d + 1$ the maximisers are the
regular simplices \cite[Corollary~1]{horvath-langi-2016}, and for $n = d + 2$
they are the convex hulls of two regular simplices of dimensions
$\lfloor d/2\rfloor$ and $\lceil d/2\rceil$ in orthogonal subspaces
\cite[Theorem~2]{horvath-langi-2016}. For $n = d + 3$ and odd $d$ they are
the convex hulls of three regular simplices of dimensions $\lfloor d/3\rfloor$
or $\lceil d/3\rceil$ in mutually orthogonal subspaces
\cite[Theorem~3]{horvath-langi-2016}. In dimension four the cases $n = 7$ to
$10$ were settled in \cite{medgyes-maxvol-d4-combined}.

In dimension five these results settle $n \leq 8$, and $n = 9$ is the
smallest open case. In each settled case the maximiser is the convex hull of
$n - d$ regular simplices, with dimensions as equal as possible, in mutually
orthogonal subspaces. For $n = 9$ this suggests a regular triangle and three
segments, that is, a regular triangle and three diameters of
$\mathbb{S}^{4}$ in mutually orthogonal linear subspaces. Since maximisers are
simplicial, it suffices to compare the combinatorial types of simplicial
$5$-polytopes with nine vertices. There are $322$ of them, as Fukuda, Miyata
and Moriyama showed \cite[Theorem~1.2, part (b)]{fukuda-miyata-moriyama-2013},
and we use their list of the facets of each type.

We prove that the triangle and the three diameters are the only maximiser.

\begin{theorem}
  \label{thm:intro}
  The largest volume of a $5$-polytope with nine vertices inscribed in
  $\mathbb{S}^{4}$ is
  \[
    \frac{\sqrt{3}}{10} = 0.173205\ldots.
  \]
  It is attained only by the convex hull of a regular triangle inscribed in $\mathbb{S}^{4}$ and three
  diameters of $\mathbb{S}^{4}$, in four mutually orthogonal linear subspaces,
  up to orthogonal transformations.
\end{theorem}

This is Theorem~\ref{thm:v59}. The proof goes through the combinatorial types
one by one, as in \cite{medgyes-maxvol-d4-combined}. On the type of the
optimum, whose boundary complex is the join of the boundary of a triangle and
three $0$-spheres, the signed volume is a single $5 \times 5$ determinant, and
we bound it sharply by Fischer's inequality and a bound on the area vector of
a triangle with vertices on the sphere. Each of the other $321$ types is
excluded by a sum-of-squares certificate \cite{parrilo-2003}, a polynomial
identity with rational coefficients, checked in exact arithmetic, that bounds
the volume of every inscribed polytope of that type by $173/1000$. A
certificate cannot give the sharp bound, since its bound is rational and
$\sqrt{3}/10$ is not. After the background in Section~\ref{sec:prelim},
Sections~\ref{sec:type} and~\ref{sec:bound} treat the type of the optimum,
Section~\ref{sec:other} the other types, and Section~\ref{sec:computation}
describes the computation.

\section{Preliminaries}
\label{sec:prelim}

\subsection{Inscribed polytopes}

\begin{cited}{Notation}{{\cite[Section~1]{horvath-langi-2016}}}
  Throughout the paper, by a polytope we mean a convex polytope. The vertex set
  of a polytope $P$ is denoted by $V(P)$. We denote the family of
  $d$-dimensional polytopes, with $n$ vertices and inscribed in the unit sphere
  $\mathbb{S}^{d-1}$, by $\mathcal{P}_{d}(n)$. We denote $d$-dimensional
  volume by $\vol_{d}$, and set
  $v_{d}(n) = \max\{\vol_{d}(P) : P \in \mathcal{P}_{d}(n)\}$.
\end{cited}

Two polytopes are \emph{combinatorially equivalent} if their facet--vertex
incidence matrices differ only by permutations of rows and columns
\cite[Section~15.1.1]{henk-richter-gebert-ziegler-2017}. For simplicial
polytopes this means that a bijection between the vertex sets carries the
vertex sets of the facets of one onto those of the other.

\begin{cited}{Definition 1}{{\cite[Section~2]{horvath-langi-2016}}}
  Let $P \in \mathcal{P}_{d}(n)$ be a $d$-polytope with
  $V(P) = \{p_{1}, p_{2}, \ldots, p_{n}\}$. If for each $i$, there is an open
  set $U_{i} \subset \mathbb{S}^{d-1}$ such that $p_{i} \in U_{i}$, and for any
  $q \in U_{i}$, we have
  \begin{equation*}
    \vol_{d}\bigl(\conv((V(P) \setminus \{p_{i}\}) \cup \{q\})\bigr)
      \leq \vol_{d}(P),
  \end{equation*}
  then we say that $P$ satisfies Property Z.
\end{cited}

For $n \geq d + 1$, $v_{d}(n)$ is attained, and every
$P \in \mathcal{P}_{d}(n)$ with $\vol_{d}(P) = v_{d}(n)$ satisfies Property Z
\cite[Remarks~2.1 and~2.4]{medgyes-maxvol-d4-combined}. With the following
lemma, this reduces the problem to simplicial polytopes.

\begin{lemma}[{\cite[Lemma~1, part (1.2)]{horvath-langi-2016}}]
  \label{lem:simplicial}
  Every $P \in \mathcal{P}_{d}(n)$ satisfying Property Z is simplicial.
\end{lemma}

\subsection{Signed volume}

For $v_{1}, \ldots, v_{d} \in \mathbb{R}^{d}$, $\det(v_{1}, \ldots, v_{d})$
denotes the determinant of the matrix with columns $v_{1}, \ldots, v_{d}$.

\begin{definition}[{\cite[Definition~2.6]{medgyes-maxvol-d4-combined}}]
  \label{def:oriented-complex}
  An \emph{orientation} of a finite set is an ordering of its elements up to
  even permutations. Let $\mathcal{C} = (n, \mathcal{F})$, where
  $\mathcal{F}$ is a finite set of ordered $d$-tuples
  $F = (F_{1}, \ldots, F_{d})$ of distinct elements of $\{1, \ldots, n\}$,
  called facets. Deleting $F_{a}$ gives a ridge, with the orientation of
  $(F_{1}, \ldots, \widehat{F_{a}}, \ldots, F_{d})$ if $a$ is even and the
  opposite one if $a$ is odd. The orientation of $\mathcal{C}$ is
  \emph{coherent} if every ridge lies in exactly two facets and these induce
  opposite orientations on it.
\end{definition}

We write $p_{F}$ for the set $\{p_{F_{1}}, \ldots, p_{F_{d}}\}$.

\begin{definition}[{\cite[Definition~2.7]{medgyes-maxvol-d4-combined}}]
  \label{def:signed-volume}
  A point $p = (p_{1}, \ldots, p_{n}) \in (\mathbb{R}^{d})^{n}$
  \emph{realises} $\mathcal{C}$ if $P = \conv\{p_{1}, \ldots, p_{n}\}$ has
  $n$ distinct vertices $p_{1}, \ldots, p_{n}$ and its facets are exactly the
  simplices
  $\conv p_{F}$, $F \in \mathcal{F}$. The \emph{signed volume} of $p$ is
  \begin{equation}
    \label{eq:signed-volume}
    D(p) = \sum_{F \in \mathcal{F}} \det(p_{F_{1}}, \ldots, p_{F_{d}}).
  \end{equation}
\end{definition}

\begin{lemma}[{\cite[Lemma~2.8]{medgyes-maxvol-d4-combined}}]
  \label{lem:volume}
  If the orientation of $\mathcal{C}$ is coherent and $p$ realises
  $\mathcal{C}$, then
  \[
    d!\,\vol_{d}(\conv\{p_{1}, \ldots, p_{n}\}) = |D(p)|.
  \]
\end{lemma}

\subsection{Convexity certificates}

Types other than that of the optimum are excluded by the certificates of
\cite[Section~6]{medgyes-maxvol-d4-combined}, which are defined there for every
$d$. We write $x_{i} = (x_{i,1}, \ldots, x_{i,d})$ for the coordinates of
$p_{i}$ and regard $D$ as a polynomial in the $x_{i,a}$.

\begin{definition}[{\cite[Definition~6.1]{medgyes-maxvol-d4-combined}}]
  \label{def:facet-polynomial}
  For $F \in \mathcal{F}$ and $j \in \{1, \ldots, n\}$ with $j \notin F$, the
  \emph{facet polynomial} is
  \begin{equation}
    \label{eq:facet-polynomial}
    A_{F,j}(x) = \det\bigl(x_{F_{1}} - x_{j}, \ldots, x_{F_{d}} - x_{j}\bigr).
  \end{equation}
\end{definition}

\begin{definition}[{\cite[Definition~6.3]{medgyes-maxvol-d4-combined}}]
  \label{def:convexity-certificate}
  Let $v_{1}(x), \ldots, v_{r}(x)$ be vectors of monomials of degree at most
  $\lceil d/2 \rceil$ in the $x_{i,a}$. A \emph{convexity certificate} for $\mathcal{C}$ and
  $\beta \in \mathbb{Q}$ consists of symmetric positive definite matrices
  $Q_{1}, \ldots, Q_{r}$ with rational entries, polynomials
  $h_{1}, \ldots, h_{n}$ with rational coefficients, and rationals
  $\lambda_{F,j} \geq 0$ for $F \in \mathcal{F}$ and $j \notin F$, such that
  \begin{equation}
    \label{eq:convexity-certificate}
    \beta - D(x)
    = \sum_{b=1}^{r} v_{b}(x)^{\mathsf{T}} Q_{b}\, v_{b}(x)
      + \sum_{F \in \mathcal{F}} \sum_{j \notin F} \lambda_{F,j}\, A_{F,j}(x)
      + \sum_{i=1}^{n} h_{i}(x)\bigl(|x_{i}|^{2} - 1\bigr)
  \end{equation}
  holds identically as polynomials in the $x_{i,a}$.
\end{definition}

For $d = 5$ the monomials have degree at most $3$.

\begin{proposition}[{\cite[Proposition~6.4]{medgyes-maxvol-d4-combined}}]
  \label{prop:convexity-certificate}
  Suppose the orientation of $\mathcal{C}$ is coherent and a convexity
  certificate for $\mathcal{C}$ and $\beta$ exists. Then every polytope
  inscribed in $\mathbb{S}^{d-1}$ that realises $\mathcal{C}$ has volume at
  most $\beta/d!$.
\end{proposition}

A convexity certificate is finite rational data, and the exact verifier of
\cite[Section~6.3]{medgyes-maxvol-d4-combined} checks the hypotheses of
Proposition~\ref{prop:convexity-certificate} in rational arithmetic: the signs of the multipliers, the
identity \eqref{eq:convexity-certificate} coefficient by coefficient, the
positive definiteness of the $Q_{b}$, and the coherence of the stored facets
and their vertex sets.

\subsection{Bivectors}

\begin{definition}
  The space $\Lambda^{2}\mathbb{R}^{N}$ of \emph{bivectors} is the space of
  real skew-symmetric $N \times N$ matrices. The \emph{wedge product} of
  $v, w \in \mathbb{R}^{N}$ is the bivector
  $v \wedge w = vw^{\mathsf{T}} - wv^{\mathsf{T}}$. On
  $\Lambda^{2}\mathbb{R}^{N}$ we use the inner product
  $\langle X, Y\rangle = \frac12\operatorname{tr}(X^{\mathsf{T}}Y)$ and the
  norm $|X| = \langle X, X\rangle^{1/2}$.
\end{definition}

The wedge product is bilinear and $w \wedge v = -\,v \wedge w$, so
$v \wedge v = 0$.

\begin{lemma}[Lagrange's identity]
  \label{lem:lagrange}
  For $a, b \in \mathbb{R}^{N}$,
  $|a \wedge b|^{2} = |a|^{2}|b|^{2} - (a \cdot b)^{2}$.
\end{lemma}

\begin{proof}
  With $X = a \wedge b$, we have $X^{\mathsf{T}}X = (ba^{\mathsf{T}} -
  ab^{\mathsf{T}})(ab^{\mathsf{T}} - ba^{\mathsf{T}})$, and since
  $\operatorname{tr}(uv^{\mathsf{T}}wz^{\mathsf{T}}) = (v \cdot w)(u \cdot z)$,
  its trace is $2|a|^{2}|b|^{2} - 2(a \cdot b)^{2}$, which is
  $2|X|^{2}$.
\end{proof}

We use it in the form $|a \wedge b| \leq |a|\,|b| \leq
\frac12(|a|^{2} + |b|^{2})$, where both inequalities are equalities if and
only if $a \cdot b = 0$ and $|a| = |b|$.

\subsection{Direct sums}

\begin{definition}[{\cite[Definition~2.16]{medgyes-maxvol-d4-combined}}]
  Let $P \subseteq \mathbb{R}^{d}$ and $P' \subseteq \mathbb{R}^{d'}$ be a
  $d$-polytope and a $d'$-polytope, both with the origin in their interiors.
  Their \emph{direct sum} is
  $P \oplus P' = \conv(\{(p, 0) : p \in P\} \cup \{(0, p') : p' \in P'\})$.
\end{definition}

By \cite[Section~15.1.3]{henk-richter-gebert-ziegler-2017}, if $P$ has $n$
vertices and $m$ facets and $P'$ has $n'$ vertices and $m'$ facets, then
$P \oplus P'$ is $(d + d')$-dimensional, with $n + n'$ vertices and
$m \cdot m'$ facets.

\section{The type of a triangle and three diameters}
\label{sec:type}

We first describe the boundary complex of the direct sum of a triangle and
three segments, together with a coherent orientation.

\begin{definition}
  \label{def:K}
  Label the nine vertices by $a_{1}, a_{2}, a_{3}$ (the vertices of the
  triangle, with indices modulo $3$) and three pairs
  $\{p_{1}, q_{1}\}$, $\{p_{2}, q_{2}\}$, $\{p_{3}, q_{3}\}$ (the endpoints of
  the three segments). For each edge $(a_{i}, a_{i+1})$ of the triangle
  ($i \in \mathbb{Z}_{3}$) and each choice $s = (s_{1}, s_{2}, s_{3})$ with
  $s_{k} \in \{p_{k}, q_{k}\}$, let
  $\varepsilon(s) = (-1)^{\#\{k : s_{k} = q_{k}\}}$, and define the ordered
  facet
  \[
    F_{i,s} =
    \begin{cases}
      (a_{i}, a_{i+1}, s_{1}, s_{2}, s_{3}), & \varepsilon(s) = 1,\\
      (a_{i+1}, a_{i}, s_{1}, s_{2}, s_{3}), & \varepsilon(s) = -1.
    \end{cases}
  \]
  Let $\mathcal{K} = (9, \mathcal{F})$, where $\mathcal{F}$ consists of the
  $3 \cdot 2^{3} = 24$ facets $F_{i,s}$.
\end{definition}

As a simplicial complex, $\mathcal{K}$ is the join of the boundary of a
triangle and three $0$-spheres: each facet combines one edge of $a_{1}a_{2}a_{3}$
with one vertex from each pair $\{p_{k}, q_{k}\}$. On the optimum, replacing a
vertex $p_{k} = e_{k+2}$ by its antipode $q_{k} = -e_{k+2}$ reverses the sign
of the determinant; swapping $a_{i}$ and $a_{i+1}$ whenever $s$ contains an
odd number of $q_{k}$'s compensates for these sign changes, so $F_{i,s}$ has
the orientation of $(a_{i}, a_{i+1}, s_{1}, s_{2}, s_{3})$ when
$\varepsilon(s) = 1$ and the opposite one when $\varepsilon(s) = -1$.

\begin{lemma}
  \label{lem:coherent}
  The orientation of $\mathcal{K}$ is coherent.
\end{lemma}

\begin{proof}
  Reversing the orientation of a facet reverses the orientation it induces on
  every ridge, so $F_{i,s}$ induces the same orientation as
  $(a_{i}, a_{i+1}, s_{1}, s_{2}, s_{3})$ when $\varepsilon(s) = 1$ and the
  opposite one when $\varepsilon(s) = -1$. A ridge omits either a vertex of
  the triangle or a vertex $s_{k}$, so there are two cases.

  The ridge $\{a_{i}, s_{1}, s_{2}, s_{3}\}$ lies in exactly the facets
  $F_{i-1,s}$ and $F_{i,s}$, which contain the two edges of the triangle
  through $a_{i}$. Both carry the same sign $\varepsilon(s)$, so it suffices
  to compare $(a_{i-1}, a_{i}, s_{1}, s_{2}, s_{3})$ and
  $(a_{i}, a_{i+1}, s_{1}, s_{2}, s_{3})$. Deleting entry~$1$ of the first,
  an odd position, gives the opposite of $(a_{i}, s_{1}, s_{2}, s_{3})$;
  deleting entry~$2$ of the second, an even position, gives
  $(a_{i}, s_{1}, s_{2}, s_{3})$ itself.

  The ridge obtained from $F_{i,s}$ by omitting $s_{k}$ lies in exactly
  $F_{i,s}$ and $F_{i,s'}$, where $s'$ differs from $s$ only in its $k$-th
  entry. Both induce it by deleting entry $k + 2$ of
  $(a_{i}, a_{i+1}, \ldots)$, so before the signs they induce the same
  orientation; since $\varepsilon(s') = -\varepsilon(s)$, they induce
  opposite ones.
\end{proof}

\begin{lemma}
  \label{lem:det}
  For every $x = (a_{1}, a_{2}, a_{3}, p_{1}, q_{1}, p_{2}, q_{2}, p_{3},
  q_{3}) \in (\mathbb{R}^{5})^{9}$,
  \[
    D(x) = \det\bigl(a_{2} - a_{1},\ a_{3} - a_{1},\ p_{1} - q_{1},\
      p_{2} - q_{2},\ p_{3} - q_{3}\bigr).
  \]
\end{lemma}

\begin{proof}
  By the orientation of $F_{i,s}$ noted after Definition~\ref{def:K},
  $D(x) = \sum_{i}\sum_{s} \varepsilon(s)\det(a_{i}, a_{i+1}, s_{1}, s_{2},
  s_{3})$. Since $\varepsilon(s)$ is the product of $+1$ for $s_{k} = p_{k}$
  and $-1$ for $s_{k} = q_{k}$, multilinearity in the last three columns gives
  \[
    \sum_{s} \varepsilon(s)\det(a_{i}, a_{i+1}, s_{1}, s_{2}, s_{3})
    = \det(a_{i}, a_{i+1}, p_{1} - q_{1}, p_{2} - q_{2}, p_{3} - q_{3}).
  \]
  Abbreviating the last three columns by $w$ and expanding the first two,
  \[
    \det(a_{2} - a_{1}, a_{3} - a_{1}, w)
    = \det(a_{2}, a_{3}, w) - \det(a_{2}, a_{1}, w) - \det(a_{1}, a_{3}, w)
    = \sum_{i \in \mathbb{Z}_{3}} \det(a_{i}, a_{i+1}, w),
  \]
  since $\det(a_{1}, a_{1}, w) = 0$ and swapping two columns changes the sign.
\end{proof}

\begin{lemma}
  \label{lem:realise}
  Let $e_{1}, \ldots, e_{5}$ be an orthonormal basis of $\mathbb{R}^{5}$, and
  let
  \[
    a_{i} = \cos\tfrac{2\pi i}{3}\,e_{1} + \sin\tfrac{2\pi i}{3}\,e_{2}, \qquad
    p_{k} = e_{k+2}, \qquad q_{k} = -e_{k+2}
  \]
  for $i, k = 1, 2, 3$. Then $P = \conv\{a_{i}, p_{k}, q_{k}\} \in
  \mathcal{P}_{5}(9)$, the point $(a_{1}, a_{2}, a_{3}, p_{1}, q_{1}, p_{2},
  q_{2}, p_{3}, q_{3})$ realises $\mathcal{K}$, and
  $\vol_{5}(P) = \sqrt{3}/10$.
\end{lemma}

\begin{proof}
  $P$ is the direct sum of an equilateral triangle inscribed in the unit
  circle of $\spn(e_{1}, e_{2})$ and three segments $[-e_{k+2}, e_{k+2}]$,
  all with the origin in their relative interiors. If two polytopes contain
  the balls of radius $r$ about the origin, their direct sum contains the
  ball of radius $r/\sqrt{2}$, so each partial sum again has the origin in
  its interior. By the facts on direct
  sums in Section~\ref{sec:prelim}, applied three times, $P$ is
  $5$-dimensional and has $9$ vertices and $3 \cdot 2^{3} = 24$ facets. All
  nine points are unit vectors, so $P \in \mathcal{P}_{5}(9)$.

  It remains to show that each of the $24$ distinct simplices
  $\conv\{a_{i}, a_{i+1}, s_{1}, s_{2}, s_{3}\}$ is a facet. Fix $i$ and $s$,
  let $\sigma_{k} = 1$ if $s_{k} = p_{k}$ and $\sigma_{k} = -1$ otherwise,
  let $\nu_{i} = \cos\frac{(2i+1)\pi}{3}\,e_{1} + \sin\frac{(2i+1)\pi}{3}\,e_{2}$,
  the unit vector towards the midpoint of the edge from $a_{i}$ to
  $a_{i+1}$, and let
  \[
    \varphi(x) = 2\,\nu_{i} \cdot x + \sum_{k=1}^{3} \sigma_{k}\, e_{k+2} \cdot x.
  \]
  At $a_{j}$ the sum vanishes and
  $2\,\nu_{i} \cdot a_{j} = 2\cos\frac{(2j-2i-1)\pi}{3}$, which equals $1$
  for $j \in \{i, i+1\}$ and $-2$ for the third vertex. At $\pm e_{m+2}$ the
  first term vanishes and the sum is $\pm\sigma_{m} \leq 1$, with equality
  only at $s_{m}$. Since $\varphi$ is linear and $\varphi \leq 1$ at every
  vertex, $\varphi \leq 1$ on $P$ and
  $P \cap \{\varphi = 1\} = \conv\{a_{i}, a_{i+1}, s_{1}, s_{2}, s_{3}\}$.
  This face is $4$-dimensional, as $a_{i}, a_{i+1}$ span
  $\spn(e_{1}, e_{2})$ and $s_{k} = \pm e_{k+2}$, so the five points are
  linearly, hence affinely, independent. Thus the $24$ simplices are facets,
  and since $P$ has $24$ facets, they are all of them.

  By Lemmas~\ref{lem:coherent}, \ref{lem:volume} and~\ref{lem:det},
  $5!\,\vol_{5}(P)$ is the absolute value of the determinant of
  Lemma~\ref{lem:det}. Here $a_{2} - a_{1}$ and $a_{3} - a_{1}$ span a
  triangle of area $\frac{3\sqrt{3}}{4}$ in $\spn(e_{1}, e_{2})$ (so their
  $2 \times 2$ determinant has absolute value $\frac{3\sqrt{3}}{2}$) and
  $p_{k} - q_{k} = 2e_{k+2}$, so
  $|D| = \frac{3\sqrt{3}}{2} \cdot 2^{3} = 12\sqrt{3}$ and
  $\vol_{5}(P) = 12\sqrt{3}/5! = \sqrt{3}/10$.
\end{proof}

\begin{lemma}
  \label{lem:labelling}
  Let $P \in \mathcal{P}_{5}(9)$ be combinatorially equivalent to the polytope
  of Lemma~\ref{lem:realise}. Then the vertices of $P$ can be labelled
  $a_{1}, a_{2}, a_{3}, p_{1}, q_{1}, p_{2}, q_{2}, p_{3}, q_{3}$ so that
  this $9$-tuple realises $\mathcal{K}$.
\end{lemma}

\begin{proof}
  Let $P_{0}$ be the polytope of Lemma~\ref{lem:realise}. Since $P$ and
  $P_{0}$ are combinatorially equivalent, there is a bijection
  $\phi \colon V(P_{0}) \to V(P)$ carrying the vertex sets of the facets of
  $P_{0}$ onto those of $P$. Each facet of $P_{0}$ has five vertices, so each
  facet of $P$ is a $4$-polytope with five vertices, hence a $4$-simplex.
  Labelling each vertex of $P$ by the label of its preimage under $\phi$
  gives a $9$-tuple $x$ of distinct vertices whose facet vertex sets are the
  sets $x_{F}$ for $F \in \mathcal{F}$; thus the facets of $P$ are exactly
  the simplices $\conv x_{F}$, and $x$ realises $\mathcal{K}$.
\end{proof}

\section{The bound}
\label{sec:bound}

By Lemma~\ref{lem:det} the signed volume is a single determinant; two lemmas
bound it. The first says that the area vector of three unit vectors is largest
for an equilateral triangle in a great circle.

\begin{lemma}
  \label{lem:triangle}
  Let $a_{1}, a_{2}, a_{3} \in \mathbb{R}^{N}$ be unit vectors. Then
  \[
    |(a_{2} - a_{1}) \wedge (a_{3} - a_{1})| \leq \tfrac{3\sqrt{3}}{2},
  \]
  with equality if and only if $a_{1} + a_{2} + a_{3} = 0$, that is, if
  $a_{1}, a_{2}, a_{3}$ are the vertices of an equilateral triangle inscribed
  in a unit circle centred at the origin.
\end{lemma}

\begin{proof}
  Let $A = (a_{2} - a_{1}) \wedge (a_{3} - a_{1})
  = a_{1} \wedge a_{2} + a_{2} \wedge a_{3} + a_{3} \wedge a_{1}$, and
  \[
    c = \tfrac{1}{\sqrt{3}}(a_{1} + a_{2} + a_{3}), \qquad
    y = \tfrac{1}{\sqrt{6}}(2a_{1} - a_{2} - a_{3}), \qquad
    z = \tfrac{1}{\sqrt{2}}(a_{2} - a_{3}).
  \]
  The rows $\frac{1}{\sqrt{3}}(1, 1, 1)$, $\frac{1}{\sqrt{6}}(2, -1, -1)$,
  $\frac{1}{\sqrt{2}}(0, 1, -1)$ form an orthogonal matrix, so, applied to
  each coordinate,
  $|c|^{2} + |y|^{2} + |z|^{2} = |a_{1}|^{2} + |a_{2}|^{2} + |a_{3}|^{2} = 3$.
  Expanding by bilinearity,
  \[
    y \wedge z = \tfrac{1}{\sqrt{12}}\bigl(2a_{1} \wedge a_{2}
      - 2a_{1} \wedge a_{3} + 2a_{2} \wedge a_{3}\bigr)
    = \tfrac{1}{\sqrt{3}}\,A.
  \]
  Hence, by Lagrange's identity (Lemma~\ref{lem:lagrange}),
  \[
    |A| = \sqrt{3}\,|y \wedge z|
    \leq \tfrac{\sqrt{3}}{2}\bigl(|y|^{2} + |z|^{2}\bigr)
    = \tfrac{\sqrt{3}}{2}\bigl(3 - |c|^{2}\bigr)
    \leq \tfrac{3\sqrt{3}}{2}.
  \]
  If equality holds, then $c = 0$. Conversely, if $a_{1} + a_{2} + a_{3} = 0$,
  then $1 = |a_{1} + a_{2}|^{2} = 2 + 2\,a_{1} \cdot a_{2}$, so
  $a_{i} \cdot a_{j} = -\frac12$ for $i \neq j$: the $a_{i}$ are the vertices of an
  equilateral triangle with side $\sqrt{3}$ in the plane they span, whose
  centroid is the origin. Then $|A| = 2 \cdot \frac{3\sqrt{3}}{4}$, twice its
  area, by Lagrange's identity applied to $a_{2} - a_{1}$ and
  $a_{3} - a_{1}$.
\end{proof}

The second lemma is the case of Fischer's inequality
\cite[Theorem~7.8.5 and (7.8.7)]{horn-johnson-2013} that we need, applied to
the Gram matrix of $u_{1}, \ldots, u_{5}$; we include its short proof by
Gram--Schmidt orthogonalisation.

\begin{lemma}
  \label{lem:fischer}
  For $u_{1}, \ldots, u_{5} \in \mathbb{R}^{5}$,
  \[
    |\det(u_{1}, \ldots, u_{5})| \leq |u_{1} \wedge u_{2}|\,|u_{3}|\,|u_{4}|\,|u_{5}|.
  \]
  If the determinant is nonzero, equality holds if and only if $u_{3}$,
  $u_{4}$, $u_{5}$ are mutually orthogonal and orthogonal to
  $\spn(u_{1}, u_{2})$.
\end{lemma}

\begin{proof}
  If the determinant is zero there is nothing to prove. Otherwise the $u_{k}$
  are linearly independent; let $w_{k}$ be the component of $u_{k}$
  orthogonal to $\spn(u_{1}, \ldots, u_{k-1})$. Since $u_{k} - w_{k}$ is a
  combination of $u_{1}, \ldots, u_{k-1}$, subtracting it does not change the
  determinant, so $\det(u_{1}, \ldots, u_{5}) = \det(w_{1}, \ldots, w_{5})$.
  The $w_{k}$ are mutually orthogonal, so the matrix $W$ with columns $w_{k}$
  satisfies $W^{\mathsf{T}}W = \operatorname{diag}(|w_{k}|^{2})$, and
  $|\det W| = |w_{1}| \cdots |w_{5}|$. Here
  $w_{2} = u_{2} - \frac{u_{1} \cdot u_{2}}{|u_{1}|^{2}}\,u_{1}$, so
  $|w_{1}|^{2}|w_{2}|^{2} = |u_{1}|^{2}|u_{2}|^{2} - (u_{1} \cdot u_{2})^{2}
  = |u_{1} \wedge u_{2}|^{2}$ by Lagrange's identity. For $k = 3, 4, 5$,
  $|w_{k}| \leq |u_{k}|$, with equality if and only if $u_{k}$ is orthogonal
  to $u_{1}, \ldots, u_{k-1}$. All factors are positive, so equality holds if
  and only if it holds for $k = 3, 4, 5$, which is the stated condition.
\end{proof}

\begin{theorem}
  \label{thm:main}
  Suppose $x = (a_{1}, a_{2}, a_{3}, p_{1}, q_{1}, p_{2}, q_{2}, p_{3}, q_{3})
  \in (\mathbb{S}^{4})^{9}$ realises $\mathcal{K}$, and let $P$ be the convex
  hull of these points. Then
  \[
    \vol_{5}(P) \leq \frac{\sqrt{3}}{10} = 0.173205\ldots,
  \]
  with equality if and only if $q_{k} = -p_{k}$ for $k = 1, 2, 3$, the
  triangle $a_{1}a_{2}a_{3}$ is equilateral with centroid at the origin, and
  $p_{1}, p_{2}, p_{3}$ are mutually orthogonal and orthogonal to the plane of
  the triangle; that is, if $P$ is the polytope of Lemma~\ref{lem:realise} up
  to an orthogonal transformation.
\end{theorem}

\begin{proof}
  Let $u_{1} = a_{2} - a_{1}$, $u_{2} = a_{3} - a_{1}$ and
  $u_{k+2} = p_{k} - q_{k}$ for $k = 1, 2, 3$. By Lemmas~\ref{lem:coherent},
  \ref{lem:volume} and~\ref{lem:det},
  $5!\,\vol_{5}(P) = |\det(u_{1}, \ldots, u_{5})|$, which is positive, since
  the facets of $P$ are the $4$-simplices $\conv x_{F}$, so $P$ is
  $5$-dimensional.
  Steps~1--3 each prove one inequality and record when it is an equality.

  \emph{Step 1: Lemma~\ref{lem:fischer}.}
  $|\det(u_{1}, \ldots, u_{5})| \leq |u_{1} \wedge u_{2}|\,|u_{3}|\,|u_{4}|\,|u_{5}|$,
  with equality if and only if $p_{1} - q_{1}$, $p_{2} - q_{2}$,
  $p_{3} - q_{3}$ are mutually orthogonal and orthogonal to
  $\spn(u_{1}, u_{2})$.

  \emph{Step 2: diameters.} Since $p_{k}$ and $q_{k}$ are unit vectors,
  $|u_{k+2}| \leq 2$, with equality if and only if $q_{k} = -p_{k}$.

  \emph{Step 3: Lemma~\ref{lem:triangle}.}
  $|u_{1} \wedge u_{2}| \leq \frac{3\sqrt{3}}{2}$, with equality if and only
  if $a_{1} + a_{2} + a_{3} = 0$.

  Hence
  \[
    5!\,\vol_{5}(P)
    \stackrel{\text{Step 1}}{\leq} |u_{1} \wedge u_{2}| \prod_{k=1}^{3} |u_{k+2}|
    \stackrel{\text{Steps 2, 3}}{\leq} \tfrac{3\sqrt{3}}{2} \cdot 2^{3}
    = 12\sqrt{3},
  \]
  and $\vol_{5}(P) \leq 12\sqrt{3}/120 = \sqrt{3}/10$.

  Equality holds if and only if it holds in Steps~1--3. By Step~3 the
  triangle is equilateral with centroid at the origin, so
  $\spn(u_{1}, u_{2})$ is its plane; by Step~2, $u_{k+2} = 2p_{k}$; and by
  Step~1 the $p_{k}$ are mutually orthogonal and orthogonal to that plane.
  Completing $p_{1}, p_{2}, p_{3}$ by an orthonormal basis $e_{1}, e_{2}$ of
  the plane, chosen so that $a_{i} = \cos\frac{2\pi i}{3}\,e_{1} +
  \sin\frac{2\pi i}{3}\,e_{2}$, gives the polytope of Lemma~\ref{lem:realise},
  which attains $\sqrt{3}/10$.
\end{proof}

\begin{corollary}
  \label{cor:main}
  Every $P \in \mathcal{P}_{5}(9)$ combinatorially equivalent to the polytope
  of Lemma~\ref{lem:realise} has $\vol_{5}(P) \leq \sqrt{3}/10$, with
  equality if and only if $P$ is that polytope up to an orthogonal
  transformation.
\end{corollary}

\begin{proof}
  By Lemma~\ref{lem:labelling}, the vertices of $P$ can be labelled so that
  they realise $\mathcal{K}$. Theorem~\ref{thm:main}, applied to this
  labelling, gives the bound and its equality case.
\end{proof}

\section{The other types}
\label{sec:other}

Section~\ref{sec:bound} bounds the volume of the type of
Lemma~\ref{lem:realise}. This section bounds every other simplicial type below
it, by the certificates of Section~\ref{sec:prelim}.

\begin{theorem}[{\cite[Theorem~1.2, part (b)]{fukuda-miyata-moriyama-2013}}]
  \label{thm:fmm}
  There are exactly $47923$ combinatorial types of $5$-polytopes with nine
  vertices, and $322$ of them are simplicial.
\end{theorem}

Fukuda, Miyata and Moriyama list these types in a file with one line per type,
giving the vertex sets of its facets on the vertices $0, \ldots, 8$
\artref{data}. The simplicial types are those whose facets all have five
vertices; they are the last $322$ lines, and we label them
\texttt{fmm-9-0} to \texttt{fmm-9-321} in file order.

\begin{lemma}
  \label{lem:data}
  The types \texttt{fmm-9-0} to \texttt{fmm-9-321} are pairwise distinct and
  are all the combinatorial types of simplicial $5$-polytopes with nine
  vertices. Each has a coherent orientation, and the type of
  \texttt{fmm-9-1} is that of the polytope of Lemma~\ref{lem:realise}.
\end{lemma}

\begin{proof}
  We check by exact computation \artref{catalogue}, \artref{tests} that
  exactly $322$ lines of the file have only $5$-element facets, that in each
  of them every $4$-subset of a facet lies in exactly two facets, and that the
  $322$ facet systems have pairwise distinct canonical forms under
  relabelling. Since every line of the file is a type, the $322$ lines are
  $322$ distinct simplicial types, so by Theorem~\ref{thm:fmm} they are all of them.
  Each is the boundary complex of a simplicial $5$-polytope, a $4$-sphere, so
  it has a coherent orientation; the catalogue stores one \artref{catalogue},
  and the verifier checks it. The facets of \texttt{fmm-9-1} are exactly the
  vertex sets of the facets of $\mathcal{K}$ for the triangle $\{3, 4, 5\}$
  and the pairs $\{0, 8\}$, $\{1, 7\}$, $\{2, 6\}$, which by
  Lemma~\ref{lem:realise} are those of the polytope there.
\end{proof}

The proofs below use the file only through Lemma~\ref{lem:data}: the
certificates hold for any coherent orientation, and the list is complete by
Theorem~\ref{thm:fmm}.

\begin{proposition}
  \label{prop:rivals}
  Every simplicial $P \in \mathcal{P}_{5}(9)$ that is not combinatorially
  equivalent to the polytope of Lemma~\ref{lem:realise} has
  $\vol_{5}(P) \leq 173/1000$.
\end{proposition}

\begin{proof}
  By Lemma~\ref{lem:data}, $P$ is combinatorially equivalent to
  \texttt{fmm-9-$k$} for some $k \neq 1$. For each of these $321$ values of
  $k$, the catalogue \artref{catalogue} gives a coherently oriented
  $\mathcal{C}_{k} = (9, \mathcal{F}_{k})$ whose facet vertex sets are those
  of \texttt{fmm-9-$k$}, and there is a convexity certificate for
  $\mathcal{C}_{k}$ and $\beta = 519/25$ that passes the checks of the exact
  verifier \artref{verifier}, \cite{medgyes-certificates-d5-2026}
  (Section~\ref{sec:computation}). Since $P$ is combinatorially equivalent to
  \texttt{fmm-9-$k$}, its vertices can be listed as
  $p = (p_{1}, \ldots, p_{9})$ so that $p$ realises $\mathcal{C}_{k}$, and
  Proposition~\ref{prop:convexity-certificate} gives
  $\vol_{5}(P) \leq \beta/5! = 173/1000$.
\end{proof}

\begin{theorem}
  \label{thm:v59}
  \[
    v_{5}(9) = \frac{\sqrt{3}}{10} = 0.173205\ldots,
  \]
  and every $P \in \mathcal{P}_{5}(9)$ with $\vol_{5}(P) = v_{5}(9)$ is, up to
  an orthogonal transformation, the polytope of Lemma~\ref{lem:realise}: the
  convex hull of a regular triangle inscribed in $\mathbb{S}^{4}$ and three
  diameters of $\mathbb{S}^{4}$, in four mutually orthogonal linear subspaces.
\end{theorem}

\begin{proof}
  By Lemma~\ref{lem:realise}, $v_{5}(9) \geq \sqrt{3}/10$.

  Let $P \in \mathcal{P}_{5}(9)$ with $\vol_{5}(P) = v_{5}(9)$, which exists by
  \cite[Remark~2.1]{medgyes-maxvol-d4-combined}. By
  \cite[Remark~2.4]{medgyes-maxvol-d4-combined} and
  Lemma~\ref{lem:simplicial}, $P$ is simplicial. Since
  $173/1000 < \sqrt{3}/10$, Proposition~\ref{prop:rivals} shows that $P$ is
  combinatorially equivalent to the polytope of Lemma~\ref{lem:realise}, and
  Corollary~\ref{cor:main} gives $v_{5}(9) = \vol_{5}(P) \leq \sqrt{3}/10$.
  So $v_{5}(9) = \sqrt{3}/10$, and the equality case of
  Corollary~\ref{cor:main} identifies $P$.
\end{proof}

\section{Computation}
\label{sec:computation}

The proofs use only exact computations: the checks of
Lemma~\ref{lem:data} and those of the exact verifier. The certificates were
found, stored and checked by the pipeline of
\cite[Section~11]{medgyes-maxvol-d4-combined}, with the same code
\artref{pipeline}; this section lists what changes for $d = 5$.

\emph{Catalogue.} The file of Fukuda, Miyata and Moriyama is rejected unless
its SHA-256 equals the one pinned in the case table \artref{cases}. It gives
facets but no coordinates, so each simplicial line is oriented coherently by
propagating an orientation from one facet across ridges \artref{catalogue}.

\emph{Audit.} As a consistency check that the proofs do not need, the type of
the optimum is identified by an inscribed polytope with rational vertices near
that of Lemma~\ref{lem:realise}: the points $\pm e_{3}, \pm e_{4}, \pm e_{5}$
and three points
$\bigl(\frac{1 - s^{2}}{1 + s^{2}}, \frac{2s}{1 + s^{2}}, 0, 0, 0\bigr)$, with
$s$ a rational approximation, of denominator at most $10^{6}$, of
$\tan(\pi j/3 + 0.05)$ for $j = 0, 1, 2$. Its exact hull has the type of
\texttt{fmm-9-1} \artref{catalogue}.

\emph{Search.} The vector $v$ of Definition~\ref{def:convexity-certificate} consists of the monomials of
degree at most $3$ in the $45$ coordinates $x_{i,a}$, and the program is
reduced by the group of signed permutation matrices of determinant $1$ of
$\mathbb{R}^{5}$, of order $1920$, as in
\cite[Section~11.2]{medgyes-maxvol-d4-combined}. The routes, the rounding and
the exact correction are those described there.

\emph{Storage.} The certificates are stored in the format of
\cite[Section~11.3]{medgyes-maxvol-d4-combined} \artref{archive} and deposited
at \cite{medgyes-certificates-d5-2026}. Each certificate is written as soon as
it is found, so the archive needs no separate rebuild.

Table~\ref{tab:computation} summarises the computation. Every type other
than that of the optimum is eliminated by \texttt{sym}, so every
$\lambda_{F,j} = 0$, and the optimal $t$ lies between $0.0061$ and $0.0424$.

\begin{table}[ht]
  \centering
  \caption{The computation on a $16$-core laptop with $8$ workers: the
    number of types, the routes that eliminated the other types, the
    largest Gram block without and with the symmetry reduction, the size of
    the archive, and the wall-clock time of the search.}
  \label{tab:computation}
  \begin{tabular}{rrlclr}
    \toprule
    $n$ & types & routes & block & archive & search \\
    \midrule
     9 & 322 & \texttt{sym} 321 & $1794 \to 579$ & 813\,MB & 4.1\,h \\
    \bottomrule
  \end{tabular}
\end{table}

\section*{Related work}

Ye \cite{ye-d5-n9-2026} announced the same theorem on 24 December 2026, with a
different proof.

\section*{AI assistance}

An AI assistant was used during this work, including for mathematical
discussion and drafting the text. The proofs do not depend on the assistant:
they rest on the cited results, on the arguments given here, and on the
certificates, which the exact verifier checks.

\section*{Code and data}
\label{sec:artifacts}

{\footnotesize
Everything reported here is available at \repohref, in the version tagged
\href{\repobase/tree/\repocommit}{\texttt{\repocommit}}, and the certificates
are deposited at \cite{medgyes-certificates-d5-2026}. The entries below are
cited as [R$k$]; they are artifacts rather than literature and are numbered
separately from the bibliography.

\begin{artifactlist}
  \item\label{art:data}\nolinkurl{data/polytope_n9d5.txt}, the list of
    Fukuda, Miyata and Moriyama of the combinatorial types of $5$-polytopes
    with nine vertices, fetched by \artpath{scripts/setup\_data.py}
  \artifact{cases}{src/inscribed/elimination/cases.py}{the bound, the
    SHA-256 of the list and the rational near-optimum, with
    \artpath{src/inscribed/elimination/maximisers.py}}
  \artifact{catalogue}{results/certificates/d5-n09}{the oriented facets of
    the $322$ simplicial types in \nolinkurl{types}, their lines in the list
    in \nolinkurl{source_lines.json}, the checks of Lemma~\ref{lem:data} in
    \nolinkurl{audit.json} and the ledger in \nolinkurl{ledger}, built by
    \artpath{src/inscribed/elimination/catalogue.py}}
  \artifact{pipeline}{scripts/eliminate\_d5n9.py}{the steps of
    Section~\ref{sec:computation}, with the search in
    \artpath{src/inscribed/sos/convexity.py}, the symmetry reduction in
    \artpath{src/inscribed/sos/reduction.py} and the rounding in
    \artpath{src/inscribed/sos/rounding.py}}
  \artifact{archive}{src/inscribed/certify/archive.py}{the file format of the
    certificates}
  \artifact{verifier}{src/inscribed/certify/convexity.py}{the exact verifier,
    with \artpath{src/inscribed/certify/verify.py} and
    \artpath{src/inscribed/combinatorics/complex.py} checking coherence}
  \artifact{tests}{tests/papers/maxvol\_d5\_n9/test\_d5n9.py}{tests of this
    paper: Lemma~\ref{lem:data} from the catalogue and from the list, the
    complex $\mathcal{K}$ and the volume in Lemma~\ref{lem:realise}, the
    printed bound and $\beta$, and the ledger}
\end{artifactlist}
}

\providecommand{\bibcommenthead}{}
\nocite{sn-settings}
\bibliographystyle{sn-mathphys-num}
\bibliography{references}

\end{document}